%% file: main_ax.tex
\documentclass[a4paper,12pt,leqno]{amsart}
\usepackage{graphicx}

\usepackage[french,english]{babel}

\usepackage[utf8]{inputenc}
\usepackage{amsmath, amssymb, amsthm}

\usepackage[alphabetic]{amsrefs}

\DeclareFontFamily{U}{mathx}{}
\DeclareFontShape{U}{mathx}{m}{n}{<-> mathx10}{}
\DeclareSymbolFont{mathx}{U}{mathx}{m}{n}
\DeclareMathAccent{\widehat}{0}{mathx}{"70}
\DeclareMathAccent{\widecheck}{0}{mathx}{"71}

\usepackage{xr} 
\usepackage{hyperref}
\usepackage[capitalise]{cleveref}
\usepackage{enumerate}

\usepackage{mathtools}

\usepackage{mathrsfs}
\usepackage[scr=rsfso]{mathalpha}

\usepackage{geometry}
\newcommand{\op}[1]{\operatorname{#1}}

\newcommand{\<}{\langle}
\renewcommand{\>}{\rangle}

\newcommand{\W}{\mathcal{W}}
\newcommand{\V}{\mathcal{V}}
\newcommand{\U}{\mathcal{U}}
\newcommand{\cR}{\mathcal{R}}
\newcommand{\lk}{\op{Lk}}

\usepackage{subcaption}
\usepackage{graphicx}

\newtheorem{theorem}{Theorem}[section]
\newtheorem{proposition}[theorem]{Proposition}

\newtheorem{corollary}[theorem]{Corollary}
\newtheorem{lemma}[theorem]{Lemma}

\theoremstyle{definition}
\newtheorem{definition}[theorem]{Definition}
\newtheorem{example}[theorem]{Example}
\newtheorem{remark}[theorem]{Remark}

\usepackage{tikz}
\usetikzlibrary{shapes.geometric}
\usetikzlibrary{calc}
\usetikzlibrary{quotes, angles}
\usetikzlibrary{graphs}
\usetikzlibrary{positioning}
\usetikzlibrary{decorations.markings}
\usepackage{xcolor}
\definecolor{ito_orange}{HTML}{E69F00}
\definecolor{ito_teal}{HTML}{56B4E9}
\definecolor{ito_green}{HTML}{009E73}
\definecolor{ito_yellow}{HTML}{F0E442}
\definecolor{ito_red}{HTML}{D53400} 

\usepackage{newpxtext}

\title{Biautomaticity of Coxeter blowups}

\author{Carl Kristof-Tessier$^{\dag \ddag}$}
\thanks{$\dag$ Partially supported by FRQNT}
\address{
    Department of Mathematics and Statistics,
    McGill University,
    Burnside Hall,
    805 Sherbrooke Street West,
    Montreal, QC,
    H3A 0B9, Canada}
\email{carl.kristoftessier@mail.mcgill.ca}

\author{Piotr Przytycki$^{\ddag}$}
\thanks{$\ddag$ Partially supported by NSERC}
\address{
    Department of Mathematics and Statistics,
    McGill University,
    Burnside Hall,
    805 Sherbrooke Street West,
    Montreal, QC,
    H3A 0B9, Canada}

\email{piotr.przytycki@mcgill.ca}

\begin{document}

\begin{abstract}
    Let $C$ be a locally finite {\rm{CAT(0)}} cube complex and let $G$ be a group acting on $C$ properly by cubical automorphisms. We prove that if $C$ contains a \emph{bipodal} $G$-cocompact subgraph, then $G$ is biautomatic. We apply this to prove that the Davis--Januszkiewicz--Scott blowups of Coxeter groups are biautomatic.
\end{abstract}

\maketitle

\section{Introduction}

The question of biautomaticity for various groups acting on non-positively curved cell complexes remains a subtle one. The most natural class of such groups are cocompactly cubulated groups which were shown to be biautomatic in \cite{NR98, Sw}. 

One would have hoped to be able to apply these results to other groups acting on wallspaces such as Coxeter groups or, more generally, groups acting on geometrically on CAT(0) Coxeter cell complexes.
In \cite{NR03} (see also \cite{BJS}), the natural wallspace structure on Coxeter groups is used to isometrically embed their Cayley graphs into CAT(0) cube complexes. However, since it is not typically possible to make the resulting cube complex cocompact, the question of biautomaticity for this family of groups remained unsolved. Our first result abstracts the criterion in \cite{OP}  that was used to finally show the biautomaticity of Coxeter groups:

\begin{definition}\label[definition]{def:bipodal_subgraph}
    For a vertex $x$ of a {\rm{CAT(0)}} cube complex $C$, let $\mathcal E_{x}$ be the set of the hyperplanes of $C$ dual to the edges containing $x$.
    We say that a subgraph $X^1\subset C^1$ is \textbf{bipodal} if it is isometrically embedded, and for any vertices $x,y\in X^0$ and any neighbors $w,z$ of $y$ on geodesic edge-paths in $X^1$ from $y$ to $x$, with the hyperplane of $C$ dual to $yw$ outside $\mathcal E_x$,
    there is a cube $R$ of~$C$ 
    \begin{itemize}
    \item containing $y,z,w$,
    \item whose all vertices lie on the geodesic edge-paths in $C^1$ from $y$ to $x$,
    \item whose all dual hyperplanes, except possibly for the hyperplane dual to $yz$, are outside $\mathcal E_x$, and
    \item such that that the vertex of $R$ opposite to $y$ belongs to $X^0$.
    \end{itemize}
\end{definition}

\begin{theorem}[Bipodality Criterion]\label{thm:biaut_criterion}
Let $C$ be a {\rm{CAT(0)}} cube complex and let $G$ be a group acting on $C$ metrically properly by cubical automorphisms. Let $X^1\subset C^1$ be a $G$-invariant cocompact subgraph. If for each $x\in X^0$ the set $\mathcal E_x$ is finite, and $X^1$ is bipodal,
then $G$ is biautomatic.
\end{theorem}

The condition that $\mathcal{E}_x$ is finite for all $x\in X^0$ is analogous to the Parallel Wall Property (see e.g.\ \cite{Guralnik, HruskaWise}). Note that if $C$ is locally finite, then this condition holds.  In fact, it can be deduced a posteriori from Lemma~\ref{lem:bound} that the assumptions of \cref{thm:biaut_criterion} imply that $C$ is locally finite.

Finally, we apply this criterion to \textit{blowup Coxeter groups} $G$. These blowup groups~$G$ are the primary example of mock reflection groups and arise in the theory of 
hyperplane arrangements. They have also been studied in representation theory, where, for example, the \emph{minimal} blowups of Coxeter groups are (cocompactly cubulated) generalized Cactus groups \cite{Cactus}*{Rem~8.13}.
Furthermore, weighted cactus groups $J^a_n$ of \cite{weighted} are blowups of the symmetric group~$S_n$ with the blow-up set $\mathcal R$ corresponding to irreducible parabolics of rank~$\geq a\geq 3$.

It was shown in \cite{DJS03}*{Cor 5.9.4} that each such $G$ acts geometrically on a \emph{{\rm CAT(0)} Coxeter cell complex} $X$ (a simultaneous generalization of the Davis complex of a Coxeter group and a CAT(0) cube complex). It follows that the Cayley graph~$X^1$ of $G$ equivariantly isometrically embeds into a CAT(0) cube complex $C$ \cite{Me}. Here, we show that $X^1$ is bipodal and that $C$ is finite dimensional, hence locally finite (by \cite{Me}): 

\begin{theorem}\label{thm:blowups_biaut}
   The Cayley graph of a blowup Coxeter group $G$ is a $G$-equivariant bipodal subgraph of a finite dimensional locally finite {\rm{CAT(0)}} cube complex. In particular, $G$ is biautomatic.
\end{theorem}

The paper is divided as follows: In Section 2, we review the theory of CAT(0) Coxeter cell complexes, and describe their associated wallspaces. In Section 3, we define the \textit{blowup} of a Coxeter group, and briefly survey relevant results. This section closely follows \cite{DJS98} and \cite{DJS03}. Finally, Section 4 is devoted to the proof of \cref{thm:blowups_biaut}, and Section 5 is devoted to the proof of \cref{thm:biaut_criterion}. The latter proof is independent from the first part of the paper, so the reader interested only in \cref{thm:biaut_criterion} is encouraged to skip Sections 2--4.

\medskip
\noindent \textbf{Acknowledgements.}  We thank Christophe Hohlweg, Fabricio Dos Santos, Sam Hughes, Joel Kamnitzer, Damian Osajda, James Parkinson, and Harry Petyt for discussions. We did not use AI.

\section{{\rm{CAT(0)}} Coxeter cell complexes}

Let $L$ be a finite simplicial complex with edge labels taking values in $\{2,3,\dots\}$. Then the \textbf{Coxeter group defined by $L$} is the group generated by the vertices of~$L$, with the relations $s^2=1$ for every vertex $s\in L^0$ and $(st)^{m_{st}}=1$ for every edge $st\subset L$ with label $m_{st}$. Although $W_L$ only depends on the 1-skeleton $L^1$, it will be convenient in what follows to take the higher-dimensional cells of $L$ into consideration.  
    
A Coxeter group $W_L$ has an associated faithful representation called the \textbf{Tits representation}: Consider a vector space $V$ with basis $\{\alpha_s\}_{s\in L^{0}}$, equipped with the symmetric bilinear form $\<\alpha_s, \alpha_t\> = -\cos\frac{\pi}{m_{st}}$.
Then $W_L$ acts faithfully on $V$ via 
\[
    s\cdot v = v - 2\<\alpha_s, v\> \alpha_s
\]
for $s\in L^0$ \cite{Davis2008GeomCoxeterGps}*{\S 6.12}. 
A Coxeter group $W_L$ is finite if and only if the bilinear form arising from the Tits representation is positive definite \cite{H}*{\S6}. In this case, the representation gives an action of $W_L$ by isometries on a Euclidean space~$V$, where conjugates of elements in $L^0$ act by reflections along hyperplanes in~$V$. These hyperplanes partition $V$ into a set of cones, on which $W_L$ acts transitively. The \textbf{fundamental cone} in $V$ is the cone supported by the hyperplanes fixed by the generators of $W_L$. We denote by $e$ the point at distance~$\frac{1}{2}$ from each supporting hyperplane in the fundamental cone.  The \textbf{Coxeter cell} of type $L$, denoted by $Z_L$, is the convex hull of $W_L\cdot e$. 

\begin{definition}
   A \textbf{Coxeter cell complex} is a Euclidean polyhedral complex whose cells are isometric to Coxeter cells. A Coxeter cell complex is \textbf{CAT(0)} if it has finitely many isometry classes of cells and its induced piecewise Euclidean metric (as defined in \cite{BH99}*{Def I.7.2}) is a CAT(0) metric.
\end{definition}

Let $X$ be a Coxeter cell complex. The work of Moussong in \cite{Moussong1988} provides a combinatorial condition on the links of vertices in $X$ characterizing when the piecewise Euclidean metric on $X$ is CAT(0).
The \textbf{combinatorial link} of a vertex $v\in X^{0}$ has a $n$-simplex for each $(n+1)$-cell incident to $v$, where each face of the simplex corresponding to a cell $Z\subset X$ corresponds to a lower dimensional cell of~$Z$ incident to $v$. Vertices of the combinatorial link correspond to edges of $X$ and these vertices are connected by an edge whenever the corresponding edges in~$X$ bound a $2n$-gon. The \textbf{labelled link}, denoted by $\op{Lk}_\ell(v, X)$ is the combinatorial link of~$v$, where edges of $\op{Lk}_\ell(v, X)$ corresponding to $2n$-gons in~$X$ have label~$n$.

\begin{example}
    Let $W_L$ be the Coxeter group defined by $L$. We will always assume that if $\Delta$ is a simplex in $L$, then $W_\Delta$ is finite. 
    The generalized \textbf{Davis complex} (or Davis--Moussong complex) $\Sigma_L$ has a Coxeter cell $Z_\Delta$ for each coset $gW_{\Delta}$, where $\Delta$ is a labelled simplex of $L$. We identify the vertices of the cell $Z_\Delta$ with the elements of $gW_\Delta$.  The faces of Coxeter cells in $\Sigma_L$ are identified whenever they correspond to the same coset in $W_L$. 
    Note that $W_L$ acts freely and transitively on the vertices of $\Sigma_L$ and that the labelled link at any vertex of $\Sigma_L$ is isomorphic to~$L$.
\end{example}

\begin{definition}
    A labelled simplicial complex $L$ is \textbf{labelled-flag} if, for every clique $\Gamma\subset L^1$, we have that $\Gamma$ spans a simplex in $L$ if and only if $W_\Gamma$ is finite.
\end{definition}

\begin{theorem}[\cite{Moussong1988}]
    \label{cor:link_condition}
    Let $X$ be a Coxeter cell complex with finitely many isometry classes of cells. Then $X$ is non-positively curved if and only if the labelled link at every vertex in $X$ is simplicial and labelled-flag.
\end{theorem}

\begin{remark}
        When $L$ is labelled-flag, $\Sigma_L$ is the usual Davis complex. In particular, Moussong's Theorem shows that the usual Davis complex is CAT(0).
\end{remark}

\subsection{Walls in CAT(0) Coxeter cell complexes}

A \textbf{midcell} in a Coxeter cell $Z=Z_\Gamma$ is the fixed point set of a reflection in $W_\Gamma$. Note that each edge $e$ in $Z$ intersects a unique midcell in $Z$, denoted by $M(e,Z)$. We say two edges $e,e'\in Z$ are \textbf{equivalent} if $M(e,Z)=M(e',Z)$. We may then extend this equivalence relation to all edges of $X$.

\begin{definition}
        The \textbf{wall} in $X$ dual to an edge $e$ of $X$ is the abstract complex $\bigsqcup_{e'\in [e]} M(e',Z)/\!\sim$,  where the cell $M(e', F)$ is naturally identified with the subcomplex of $M(e', Z)$ whenever $F$ is a face of $Z$.
\end{definition}

\begin{proposition}
\label[proposition]{prop:walls_separate} 
    Let $X$ be a {\rm{CAT(0)}} Coxeter cell complex, and $\W$ a wall in $X$. Then 
    \begin{itemize}
        \item The map $f:\W\to X$ that sends cells in $\W$ to their appropriate midcells in $X$ is an isometric embedding. In particular, $\W$ can be identified with a closed and convex subset of $X$.
        \item Under this identification, the open $\frac{1}{2}$-neighborhood $N_{\frac{1}{2}}(\W)$ is convex, and isometric to $\W \times \left(-\frac{1}{2},\frac{1}{2}\right)$,
        \item $\W\subset X$ separates $X$ into two convex components, called \textbf{halfspaces}.
    \end{itemize}
\end{proposition}

In what follows, the wall $\W$ will always be identified with its image $f(\W)\subset X$. We also define the \textbf{carrier of $\W$} to be the union of cells intersecting $\W\subset X$, denoted by $N(\W$). 

The walls in $X$ allow us to isometrically embed $X^1$ into a CAT(0) cube complex $C(X)$, constructed as follows:

\begin{definition}
    Let $\mathscr{W}$ be a (possibly infinite) set of walls. 
    A \textbf{coorientation} of walls in $\mathscr{W}$ is an map~$\sigma$ that assigns to each wall $\W\in \mathscr{W}$ one of its halfspaces $\sigma(\W)$. A coorientation is \textbf{consistent} if $\sigma(\W_1) \cap \sigma(\W_2)\not= \emptyset$ for any pair $\W_1,\W_2\in \mathscr{W}$. 
    A coorientation is \textbf{well-founded} if for any $x\in X$, we have $x\in \sigma(\W)$ for all but finitely many $\W\in \mathscr{W}$.
\end{definition}

Observe that if $x$ is a vertex of a CAT(0) Coxeter cell complex $X$, then the coorientation $\sigma_x$ that assigns to each wall its halfspace containing $x$ is consistent and well-founded.

The vertex set of $C(X)$ is the set of all consistent well-founded coorientations of the walls in $X$ \cite{HruskaWise}*{Constr~3.2}. We put an edge between two coorientations if and only if the two maps differ on a single wall of $X$. Finally, vertices in $C(X)$ span a cube if and only if they span the 1-skeleton of a cube in $C(X)^1$. Note that there is a natural bijection between the walls in $X$ and the hyperplanes in $C(X)$. Under this bijection, the set $\mathcal{E}_{\sigma_x}$ of hyperplanes dual to edges containing the vertex~$\sigma_x$ corresponds to the set of walls $\mathcal E_x$ in $X$ which are not separated from $x$ by any other wall in $X$.

In \cite{Me}*{Cor 2.12} (see also \cite{KT1}*{Cor 3.7}), \cref{prop:walls_separate} is used to show that the combinatorial distance between two vertices in $X^1$ is equal to the number of walls in $X$ separating them. In particular, the map $x\mapsto \sigma_x$ defines an isometric embedding $X^1\hookrightarrow C(X)^1$.
Furthermore, if $G$ acts geometrically on $X$, then the action extends to a metrically proper action by cubical automorphisms on $C(X)$, and $X^1\subset C(X)^1$ is a $G$-invariant subgraph of $C(X)^1$ \cite{HruskaWise}*{Thm 1.4}.

\cite{Me} also gives an intrinsic definition of bipodality, which we briefly review below. 
Let $\W, \W'$ be distinct walls sharing a common adjacent vertex $v$. The intersection of the halfspaces of $\W, \W'$ containing $v$ is called a \textbf{sector} bounded by $\W$ and $\W'$.

\begin{definition}
    Fix a basepoint $x\in X^{0}$. A set of walls $\mathscr{W}$ is said to be \textbf{bipodal with respect to} $x$ if it satisfies the following: if $\W$ and $\W'$ are walls bounding a sector containing $x$, and $\V\neq \W, \W'$ is a wall containing $\W\cap \W'$, then $\V\in \mathscr{W}$ implies that $\W, \W'\in\mathscr{W}$.
\end{definition}

\begin{remark}\label[remark]{rmk:residues}
    The condition that $\V\supset\W\cap\W'$ is equivalent to the three walls sharing a common point in any 2-cell intersecting $\W\cap \W'$. 
    In particular, $\V\supset \W\cap \W'$ if and only if  $\W\supset \V\cap \W'$ and $\W'\supset \V\cap \W$. 
    It follows that $\V\supset \W\cap \W'$ if and only if $\W\cap\V=\W'\cap\V=\W\cap\W'$.
\end{remark}

\begin{definition}
    A CAT(0) Coxeter cell complex $X$ is \textbf{bipodal} if the set $\mathcal{E}_x$ is bipodal with respect to $x$ for any basepoint $x\in X^{0}$. Equivalently, every $x\in X^0$ and every pair of walls $\W, \W'$ bounding a sector containing $x$ satisfy the following: if $\W$ is separated from $x$ by another wall in $X$, then every wall containing $\W\cap \W'$, except possibly $\W'$, is also separated from $x$ by another wall in $X$.
\end{definition}

\begin{lemma}\label[lemma]{lem:no_bounding_2cell}
    Let $X$ be a {\rm CAT(0)} Coxeter cell complex. Let $y\in X^0$ and suppose that $w, z\in X^0$ are vertices adjacent to $y$. If $w,y,z$ are not contained in a common cell of $X$, then the concatenation $wyz$ of the edges $wy$ and $yz$ is a geodesic.
\end{lemma}

\begin{proof}
  Let $w',z'$ be the vertices corresponding to $yw$ and $yz$ in the link $\lk_\ell(y,X)$, with piecewise spherical CAT(1) metric. If $w,y,z$ are not contained in a common cell of $X$, then the combinatorial open stars of $w',z'$ in the link are disjoint. These stars contain the open $\frac{\pi}{2}$ balls around $w',z'$, and so the Alexandrov angle at $y$ between $yw$ and $yz$ equals $\pi$.
\end{proof}

\begin{lemma}
\label{lem:bip}
    A {\rm CAT(0)} Coxeter cell complex $X$ is bipodal if and only if  $X^1\subset C(X)$ is bipodal.
\end{lemma}

\begin{proof}
     Suppose that $X$ is a bipodal CAT(0) Coxeter cell complex, and let $x\in X^0$ and $w,y,z\in X^0$ be as in  \cref{def:bipodal_subgraph} . Let $\W_w$ and $\W_z$ be the walls separating~$w$ and $y$ from $z$. Note that since $w$ and $z$ lie on a combinatorial geodesic from $x$ to~$y$, the walls $\W_w$ and $\W_z$ intersect. There is some 2-cell $P\subset X^2$ containing the vertices $w,y$ and $z$, since otherwise by \cref{lem:no_bounding_2cell} we would have a geodesic triangle with two right angles formed by the midpoints of $wy, yz$ and a point in $\W_w\cap\W_z$.\footnote{Existence of $P$ would also follow if we knew that $X^1$ is {\it mediangle}, which we proved in \cite[Rem~3.9]{KT1} in dimension 2, and which will be proved in general in \cite{DST}.} Then the cube in $C(X)$ containing $x$ and dual to the hyperplanes of $C(X)$ corresponding to the walls in $X$ intersecting $P$ is as desired.

    Conversely, let $x\in X^0$, and let $\W, \W'$ bound a sector containing $x$.  Let $y\in X^1$ be a vertex adjacent to $\W$ and $\W'$ that is separated from $x$ by $\W$ and $\W'$, and let $w, z$ be the unique vertices adjacent to $y$ separated from $y$  by $\W$ and $\W'$. Let $\V$ be a wall containing $\W\cap \W'$. Note that the hyperplane of $C(X)$ corresponding to~$\V$ intersects each cube containing the images of $w,y,z$ in $C(X)$. So, if $\W\notin\mathcal{E}_x$, then applying \cref{def:bipodal_subgraph} to $w,y,z$ shows that $\V\notin \mathcal{E}_x$ except possibly when $\V=\W'$.
\end{proof}

Finally, we say that~$X$ satisfies the \textbf{Bounded Pairwise Intersection (BPI) Property} if the size of a collection of pairwise intersecting walls in $X$ is uniformly bounded. Equivalently,~$X$ satisfies the BPI Property if and only if $C(X)$ is finite dimensional. 

\begin{theorem}[\cite{Me}]\label{thm:bip_BPI_implies_PW}
    Suppose that $X$ is a locally finite {\rm{CAT(0)}} Coxeter cell complex. If $X$ is bipodal and satisfies the BPI Property, then $C(X)$ is locally finite.
\end{theorem}

Applying the above result with \cref{thm:biaut_criterion} gives us:
\begin{corollary}
    Suppose that $G$ acts geometrically on a {\rm CAT(0)} Coxeter cell complex~$X$. If $X$ is bipodal and satisfies the BPI Property, then $G$ is biautomatic.
\end{corollary}

\section{Blowup Coxeter groups}

Let $L$ be a labelled simplicial complex, and $\Sigma_L$ be the generalized Davis complex associated to $L$.
Roughly speaking, a blowup of $\Sigma_L$ is a procedure that replaces a subset of cells $Z\subset \Sigma_L$ with the bundles
\[
        \partial Z \times [-1,1]/\{(x,t)\sim(a(x), -t) \},
\]
where $a:Z\to Z$ is the antipodal map. However, some consistency conditions are required:
\begin{itemize}
    \item The procedure should be $W_L$-equivariant. In other words, the blow up of a cell should only depend on its type.
    \item If a face $F$ of $Z$ is blown up, then its opposite face $a(F)$ should also be blown up. 
    \item If a face $F$ of $Z$ is blown up, then either $Z$ is also blown up, or $Z$ splits as a product $Z'\times Z''$ and the blow-up of $Z$ is the product of the blow-ups of $Z'$ and $Z''$.
\end{itemize}

We first describe the set of cells we wish to blow up in terms of sets of simplices in $L$.
Let $\mathcal{R}$ be a set of simplices in $L$. 
Given a simplex $\Delta\subset L$, we define the set $\mathcal{R}\Delta$ of \textbf{$\mathcal{R}$-maximals in $\Delta$} as the set of maximal sub-simplices of $\Delta$ contained in $\mathcal{R}$. The \textbf{$\mathcal{R}$-fixed part of $\Delta$}, denoted by $\Delta_0$, is the simplex induced on the vertices of $\Delta$ outside of $\cR\Delta$. The collection of simplices $\{\Delta_0\}\cup \mathcal{R}\Delta$ is called the \textbf{$\mathcal{R}$-decomposition of~$\Delta$}.

\begin{definition}\label[definition]{def:admissible}
    A set $\mathcal{R}$ of simplices in $L$ is called \textbf{admissible} if 
    \begin{enumerate}[\quad(1)]
        \item For all $\Delta\in \mathcal{R}$, the antipodal map $a_\Delta:\partial Z_\Delta\to \partial Z_\Delta$ is an \textbf{$\cR$-morphism}: a closed cell $Z$ has type in $\cR$ iff $a_\Delta(Z)$ has type in $\cR$.
        
        \item For any simplex $\Delta \subset L$, the cell $Z_\Delta$ decomposes as
        \[
            Z_\Delta = Z_{\Delta_0}\times \prod_{\Lambda\in \mathcal{R}\Delta}Z_{\Lambda}
        \]
    \end{enumerate}
\end{definition}

\begin{remark}\label[remark]{rmk:R-morphisms}
    Any $\Delta \in L$ induces a combinatorial involution $j_\Delta:\Delta\to \Delta$ defined on the vertices by $j_\Delta(s)=w_\Delta s w_\Delta^{-1}$, where $w_\Delta$ is the longest word in $W_\Delta$.  Condition~(1) is equivalent to $\cR_{\leq \Delta}$ being $j_\Delta$-invariant \cite[Lem 3.2.2]{DJS03} for every $\Delta \in \mathcal{R}$. Observe that $j_{\{v\}}=id$ for all $v\in L^0$.
\end{remark}

\begin{remark}
    Condition (2) is equivalent to requiring that  $\{\Delta_0\}\cup\cR\Delta$ is a \textit{join decomposition} of $\Delta$ for all simplices $\Delta\subset L$ (see Section 3.3 of \cite{DJS98}).  A join between two labelled simplices is the classical join, where added edges have label~2.
\end{remark}

\begin{example}
    \begin{enumerate}[(i)]
        \item The set $\mathcal{R}_\text{min}$ of simplices in $L$ corresponding to irreducible parabolic subgroups of $W_L$ is admissible. It is refered to as the \textbf{minimal blow-up set}.
        \item Let $L$ be the simplex with vertices $s,t,r$ and edge labels $m_{st}=2$, $m_{sr}=m_{tr}=3$. Then the set $\{\{s,r\}\}$ does not satisfy Condition (2), as the cell $Z_{\{s,t,r\}}$ is irreducible. In the same vein, the set $\{\{s,r\}, \{s,t,r\}\}$ does not satisfy Condition (1),  as $j_{\{s,t,r\}}(\{s,r\})=\{t,r\}$. Thus, any admissible set containing $\{s,r\}$ must also contain both $\{t, r\}$ and $\{s,t,r\}$.
    \end{enumerate}
\end{example}

We will follow the construction in \cite[\S 3.2]{DJS98}. To define the $\cR$-blowup $\Sigma_\#:=(\Sigma_L)_\#$, we will define a functor $(\cdot)_\#$ on the category of subcomplexes of~$\Sigma_L$, where morphisms are taken to be $\cR$-morphisms (Note that inclusions are $\cR$-morphisms). This is done by induction on the dimension of subcomplexes of $\Sigma_L$: 
Suppose we have defined the functor $(\cdot)_\#$ on the subcategory of $(n-1)$-dimensional subcomplexes of $\Sigma_L$. We first define the $\cR$-blowup of an $n$-dimensional cell $Z_\Delta$. We distinguish two cases:

\textbf{Case 1  ($\Delta\in \cR$):} By Condition (1) of  \cref{def:admissible} and functoriality, applying $(\cdot)_\#$ to $\partial Z_\Delta$ gives us an involution $(a_\Delta)_\#:(\partial Z_\Delta)_\#\to (\partial Z_\Delta)_\#$.
We then define 
    \[
            (Z_\Delta)_\#=(\partial Z_\Delta)_\# \times[-1,1]/\left\{(x, t)\sim ((a_\Delta)_\#(x), -t)\right\}.
    \]
Note that there is a natural embedding of $(\partial Z_\Delta)_\#$ as the subset \[(\partial Z_\Delta)_\# \times\{1\}\subset (Z_\Delta)_\#.\]

\textbf{Case 2 ($\Delta\notin \cR$):} Let $\{\Delta_0\}\cup \mathcal{R}\Delta$ be the $\cR$-decomposition of $\Delta$. We then define
\[
        (Z_\Delta)_\# = Z_{\Delta_0}\times \prod_{\Lambda\in \cR\Delta}(Z_\Lambda)_\#
\]
Again, the complex $(\partial Z_\Delta)_\#$ can naturally be identified with a subcomplex of~$(Z_\Delta)_\#$. 

Given an $n$-dimensional subcomplex $X\subset\Sigma_L^{n}$, we may now construct $X_\#$ by gluing the complex $Z_\#$ along $(\partial Z)_\#\subset X_\#^{(n-1)}$ for each $n$-cell $Z\subset X$.  It remains to extend $(\cdot)_\#$ to $\cR$-morphisms between $n$-dimensional subcomplexes of $\Sigma_L$. Suppose $f:Z_\Delta\to \Sigma_L^{n}$ is an $\cR$-morphism. If $\Delta\in \cR$, then we may take $f_\#=(f|_{\partial Z_\Delta})_\#\times \operatorname{id}$, since $\cR$-morphisms commute with antipodal maps \cite{DJS98}*{Lem~1.4.7}. Otherwise, note that $\cR$-morphisms preserve $\cR$-decompositions, so we may take 
\[
        f_\# = (f|_{Z_{\Delta_0}})_\#\times \prod_{\Lambda\in \cR\Delta}(f|_{Z_\Lambda})_\#.
\]

\begin{remark}
    As the blow-up of an edge is naturally isomorphic to the original edge, we will always assume without loss of generality that $\cR$ has no singletons. 
\end{remark}

The labelled link $L_\#$ of a vertex $v\in \Sigma_\#$ can be thought of as a simplicial subdivision of $L$ \cite{DJS98}*{\S 3.3}. 
To be precise, we describe by induction how a simplex $\Delta\subset L$ is subdivided into a simplicial complex~$\Delta_\#$:
If $\Delta\in \cR$, then we obtain $\Delta_\#$ by coning off  the union of subdivided simplices in $\partial \Delta$, where added edges have label 2. If $\Delta\notin \cR$, then $\Delta_\#$ is the join $\Delta_0*_{\Lambda\in \cR\Delta}\Lambda_\#$. Observe that vertices in $L_\#$ are in one to one correspondence with the set $S_\#:=\{\{v\}: v\in L^0\}\sqcup \mathcal{R}$. 

In general, $L_\#$ need not be labelled-flag, and therefore the universal cover $\widetilde\Sigma_\#$ may fail to be CAT(0). As an example, the $\{\Delta\}$-blowup of a Coxeter cell $Z_\Delta$ is non-positively curved if and only if $Z_\Delta$ has dimension $\leq2$. However, one can always ``fill in'' the missing cells of $\widetilde\Sigma_\#$ to get a CAT(0) Coxeter cell complex:

\begin{theorem}[\cite{DJS03}*{Thm 5.7.2, Lem 5.7.3}]
    There is a {\rm{CAT(0)}} Coxeter cell complex $\widehat\Sigma_\#$ whose 2-skeleton is isomorphic to that of $\widetilde\Sigma_\#$. 
\end{theorem}

Our goal is to study the group of lifts of the action of $W_L$ on $\Sigma_\#$ to $\widetilde\Sigma_\#$. Explicitly, we are interested in the following group:

\begin{definition}
    \label[definition]{def:fund_gp}
    Let $\mathcal{R}$ be an admissible set of simplices in $L$, and set \[S_\#:=\{\{v\}: v\in L^{0}\}\sqcup \mathcal{R}.\] The \textbf{blowup Coxeter group} $W_\#$ is generated by $\{\alpha_\Delta\}_{\Delta \in S_\#}$ and has the following relations:
    \begin{enumerate}
        \item $\alpha_\Delta^2=1$ for all $\Delta\in S_\#$
        \item $\left(\alpha_{\{v\}} \alpha_{\{w\}}\right)^{m(v,w)}=1$ if the edge $\{v,w\}$ is not in $\mathcal{R}$
        \item $(\alpha_\Delta \alpha_{\Delta'})^2=1$ if $W_{\Delta*\Delta'}$ is finite and $\{\Delta, \Delta'\}$ is the $\mathcal{R}$-decomposition of the simplex induced on $\Delta\cup\Delta'\subset L$.
        \item $\alpha_\Delta\alpha_{\Delta'} = \alpha_{\Delta''}\alpha_\Delta$ if $\Delta'\subset \Delta$ and $\Delta''=j_\Delta(\Delta')$.
    \end{enumerate}
\end{definition}

\begin{theorem}[\cite{DJS03}*{Thm 4.7.2}]
    The Cayley complex of $W_\#$ is isomorphic to $\widetilde\Sigma_\#^{2}$. In particular, $W_\#$ acts properly and cocompactly by automorphisms on a {\rm CAT(0)} Coxeter cell complex $\widehat\Sigma_\#$, and the action is free and transitive on the vertices of  $\widehat\Sigma_\#$.
\end{theorem}

The labelled link $\widehat L_\#$ of a vertex in $\widehat\Sigma_\#$ can also be described in terms of \cref{def:fund_gp}: It has as vertices $S_\#$, and an edge $\{\{v\}, \{w\}\}$ with label $m_{vw}$ if $\{v, w\}\notin \cR$ and an edge $\{\Delta, \Delta'\}$ with label 2 if $\Delta, \Delta'$ are as in Conditions (3)-(4). Finally, a subgraph of $\widehat L_\#^1$ spans a simplex in $\widehat L_\#$ if and only if it defines a finite Coxeter group. Note that we have $L_\#\subset \widehat L_\#$.

\subsection{Framings and gluing isomorphisms}

We briefly discuss a technical tool introduced in \cite{DJS03}. Let $X$ be a Coxeter cell complex. Denote by $E(X)$ the set of unoriented edges of $X$.

\begin{definition}
    A \textbf{framing} on $X$ is a pair $(\nabla, L)$, where $L$ is a labelled simplicial complex, and $\nabla:E(X)\to L^0$ is a map such that for all $x\in X^0$, the restriction
    \[
            \nabla_x:\lk_\ell(x, X)^0\to L^0
    \]
   of $\nabla$ extends to a label-preserving isomorphism $\widetilde\nabla_x:\lk_\ell(x, X)\to L$. In the definition presented in \cite{DJS03}, $\nabla$ might depend on the orientation of edges. We will not need to consider this case in the context of this paper.
\end{definition}

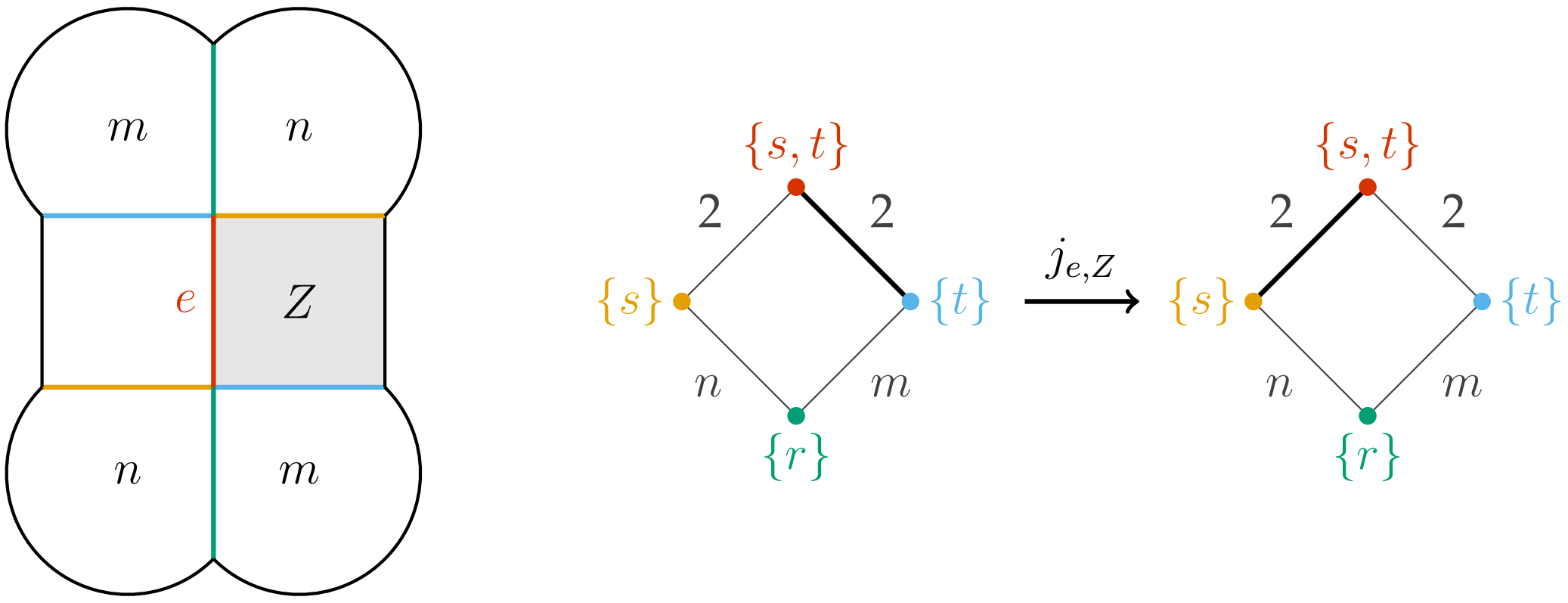
\begin{figure}
    \centering
    \input{gluing_iso}
    \unskip
    \caption{A gluing isomorphism for the blowup of an infinite triangle group defined by the graph with vertices $s,t,r$ and edge labels $m_{st}=\ell$, $m_{sr}=n$ and $m_{rt}=m$ along the edge with label $l$. For $l$ odd, the gluing isomorphism along an edge of type $\{s,t\}$ permutes $\{s\}$ and $\{t\}$, and fixes $\{s,t\}$.}
    \label{fig:gluing_iso_eg}
\end{figure}

Let $e=xy$ be an edge in $X$. For each cell $Z=Z_\Delta$ containing $e$, let $w\in W_\Delta$ be the reflection fixing the midcell dual to $e$. We get an induced isomorphism $w_*:\lk_\ell(x, Z)\to \lk_\ell(y, Z)$ and in turn an isomorphism $j_{e, Z}=\widetilde\nabla_y\circ w_*\circ\widetilde\nabla_x^{-1}$ between simplices containing $\nabla(e)$. We combine the $j_{e,Z}$  together to get an isomorphism $j_e:\op{St}(\nabla(e), L)\to \op{St}(\nabla(e), L)$, called a \textbf{gluing isomorphism}. Here, $\op{St}(v, L)$ denotes the closed star of a vertex in $L$. Note that in general, gluing isomorphism will not extend to an automorphism of $L$ (see \cref{fig:gluing_iso_eg}). 

\begin{example}[Blow-ups]\label[example]{eg:gluing_iso_blowups}
    Our main example of interest is the framing $(\op{tp}, \widehat L_\#)$ on~$\widehat\Sigma_\#$ which assigns to each edge in $\widehat\Sigma_\#$ labelled by $\alpha_\Delta$ its corresponding type $\Delta\in \widehat L_\#^0$. The gluing isomorphism determined by an edge of type $\Delta$ is the extension of the involution $j_\Delta$ defined in \cref{rmk:R-morphisms}, which is taken to be the identity on the vertices $\Delta'\supset \Delta$ (see \cite[\S 4.5]{DJS03}).
\end{example}

\begin{theorem}[\cite{DJS03}]
\label{thm:framings_iso_cond}
Let $(\nabla, L)$ be a framing on a Coxeter cell complex $X$ satisfying the following conditions:
    \begin{itemize}
        \item Each $j_e$ extends to an automorphism $\widetilde j_e$ of $L$.
        \item If $(e_1,...,e_{2n})$ is a cycle in $X$, then $\widetilde j_{e_1}\circ\cdots\circ\widetilde j_{e_{2n}}=\op{id}$.
    \end{itemize}
Then there is a covering map $\Sigma_L\to X$. In particular, if $X$ is simply connected, then $X$ is isomorphic to the generalized Davis complex of a Coxeter group.
\end{theorem}

\section{Walls of blowup Coxeter groups}

Let $\cR$ be admissible, and let $W_\#$ be the group defined in \cref{def:fund_gp}, acting freely and transitively on the vertices of the CAT(0) Coxeter cell complex $\widehat{\Sigma}_\#$.
In this section, we aim to show that the 1-skeleton of $\widehat\Sigma_\#$ is a bipodal subgraph of a finite-dimensional, locally finite CAT(0) cube complex. In view of \cref{thm:bip_BPI_implies_PW}, this amounts to showing that $\widehat\Sigma_\#$ is bipodal and satisfies the BPI Property. It will then follow from \cref{thm:biaut_criterion} that $W_\#$ is biautomatic.

\begin{definition}
    Two distinct walls $\W$ and $\V$ are \textbf{perpendicular} if they intersect and the CAT(0) projection of $\W$ onto $\V$, denoted by $\pi_\V(\W)$, is contained in $\W\cap \V$. 
\end{definition}

\begin{lemma}\label[lemma]{lem:perp_characterization}
    Let $\W, \V$ be distinct intersecting walls. Then the following are equivalent:
    \begin{enumerate}
        \item $\W$ and $\V$ are perpendicular,
        \item whenever $Z$ is a Coxeter cell intersecting $\W\cap \V$, the midcells $\W\cap Z$ and $\V\cap Z$ are perpendicular as subsets of Euclidean space,
        \item whenever $P$ is a 2-cell intersecting $\W\cap \V$, the line segments $\W\cap P$ and $\V\cap P$ are perpendicular as subsets of the Euclidean plane.
    \end{enumerate}
\end{lemma}

\begin{proof}
    Clearly, we have $(1)\Rightarrow(2)\Rightarrow(3)$. The implication  $(3)\Rightarrow (2)$ is an exercise in Euclidean geometry. We will show $(2)\Rightarrow (1)$: 
    Fix $x\in \W$ outside $\V$, and let $p=\pi_{\W\cap \V}(x)$. By (2), we have that for any $y\in \V\setminus\{p\}$, the Alexandrov angle $\angle_{p}(x, y)$ is equal to $\pi/2$. But $\pi_\V(x)$ also satisfies $\angle_{\pi_\V(x)}(x,y)\geq \pi/2$ for all $y\in \V\setminus\{\pi_\V(x)\}$ \cite{BH99}*{Prop 2.4}. One must then have $p=\pi_\V(x)$, since otherwise the geodesic triangle formed by $p, \pi_\V(x)$ and $x$ would have two right angles, which is impossible in a CAT(0) space. It then follows that  $\pi_\V(\W)=\pi_{\W\cap \V}(\W)\subset \W\cap \V$, as desired.
\end{proof}

Let $(\op{tp}, \widehat L_\#)$ be the framing on $ \widehat\Sigma_\#$ from \cref{eg:gluing_iso_blowups}, where vertices of $\widehat L_\#$ are identified with the set $S_\#$. We call a wall an \textbf{$\cR$-wall} if it is dual to some edge with type in $\cR\subset \widehat L_\#^0$. 

\begin{lemma}\label[lemma]{lem:R-walls_well-defd+perp}
    Let $\V$ be a $\cR$-wall. Then every edge dual to $\V$ also has type in $\cR$. Furthermore, every wall intersecting $\V$ is perpendicular to $\V$.
\end{lemma}

\begin{proof}
Any 2-cell bounded by an edge with type in $\cR$ is a square, and relations 3 and 4 in the definition of $W_\#$ guarantee that the edge opposite to an edge with type in $\cR$ in a square also has type in $\cR$. The second assertion then follows by \cref{lem:perp_characterization}.
\end{proof}

\begin{lemma}\label[lemma]{lem:carrier_R-walls_are_prods}
    Let $\V$ be an $\cR$-wall, and let $e$ be an edge dual to $\V$. Then every cell containing $e$ splits as a product $e\times M$ for some midcell in $\V$. In particular, $N(\V)$ is isometric to $\V\times [0,1]$.
\end{lemma}

\begin{proof}
    Let $Z$ be a Coxeter cell containing $e$, and let $x$ be an endpoint of $e$. Then by relations 3 and 4 in \cref{def:fund_gp}, the labelled simplex $\lk_\ell(x, Z)$ splits as a join $e * D$ for some simplex $D$. It follows that $Z$ is isometric to $e\times Z_D$, where the Coxeter cell $Z_D$ is a midcell in $\V$.
\end{proof}

The above lemma allows us quickly deduce the ``Helly Property'' for $\cR$-walls. In fact, we prove a slightly stronger statement: 

\begin{lemma}\label[lemma]{lem:Helly+}
    Suppose that  $\V_1,\dots, \V_n$ are pairwise perpendicular walls. Then 
    \begin{enumerate}
        \item $\bigcap_{i=1}^n\V_i$ is non-empty.
        \item If  $\omega=\bigcap_{i=1}^k\W_i$ is a non-empty intersection of walls, and $\V_i$ is perpendicular to $\W_j$ for all $i,j$, then $\bigcap_{i=1}^n\V_i$ intersects $\omega$.
    \end{enumerate}  
\end{lemma}

\begin{proof}
    Part (1) follows from Part (2). We prove Part (2) by induction on $n$. 
    Suppose that $x_{n-1}$ is a point in  $\bigcap_{i=1}^{n-1}\V_i\cap\omega$, and consider the point $x_n=\pi_{\V_n}(x_{n-1})$. Since $\V_n$ is perpendicular to $\V_1,\dots,\V_{n-1}$ and $\W_1,\dots, \W_k$, we have that $x_n\in \V_i$ and~$\W_j$ for all $i,j$. Therefore, $x_n\in \bigcap_{i=1}^{n}\V_i\cap \omega$. 
\end{proof}

We now give a halfspace version of the above lemma. Note that consistent, well-founded coorientations on a set of walls $\mathscr{W}$ satisfy the \textbf{Descending Chain Condition} (DCC): there are no infinite nested chains $\sigma(\W_1)\supsetneq \sigma(\W_2)\supsetneq\dots$ with $\W_i\in \mathscr{W}$.

\begin{lemma}\label[lemma]{lem:lifting_disjointness+}
    Let $\mathscr{W}_\cR$ be the set of all $\cR$-walls in $\widehat\Sigma_\#$, and let $\sigma$ be a consistent coorientation of $\mathscr{W}_\cR$ satisfying the $\mathrm{DCC}$. Then
    \begin{enumerate}
        \item $\bigcap_{\V\in \mathscr{W}_\cR}\sigma(\V)$ is non-empty.
        \item If $\omega=\bigcap_{i=1}^k\W_i$ is a non-empty intersection of walls (possibly outside $\mathscr{W}_\cR$), and $\sigma(\V)$ intersects $\omega$ for each $\V\in  \mathscr{W}_\cR$,  then $\bigcap_{\V\in \mathscr{W}_\cR} \sigma(\V)$ intersects $\omega$.
    \end{enumerate}
\end{lemma}

\begin{proof}
As before, we need only show Part (2). Let $\mathcal{E}_\sigma$ be the set of $\cR$-walls $\V$ such that for any $\cR$-wall~$\V'$, either $\V'$ intersects $\V$ or $\sigma(\V)\subset\sigma(\V')$.  This set is non-empty by the DCC. Let $\V_1,\dots, \V_n\in \mathcal{E}_\sigma$ be a maximal collection of pairwise intersecting $\cR$-walls which also intersect $\omega$. By \cref{lem:Helly+}(1), the cardinality of such a set is bounded by $\dim(\widehat \Sigma_\#)$, and by \cref{lem:Helly+}(2), $\bigcap\V_i$ intersects $\omega$. Finally, let $x\in \omega\cap\bigcap\sigma(\V_i)$ be a point in a cell containing $\omega\cap \bigcap\V_i$. If $x\notin\sigma(\V)$ for some $\cR$-wall $\V$, then $\V$ would intersect $\omega$ and $\V_1,\dots, \V_n$, contradicting the maximality of $\V_1,\dots, \V_n$. Thus $x\in \bigcap_{\cR\text{-walls}}\sigma(\V)$.
\end{proof}

Fix now a vertex $x_0$ of $\widehat{\Sigma}_\#$, and consider the complex
\[
    \widecheck\Sigma_\# := \bigcap_{\V\in \mathscr{W}_\cR} \left(\sigma_{x_0}(\V)\setminus N_{\frac{1}{2}}(\V)\right)
\]
By \cref{lem:carrier_R-walls_are_prods}, 
$N_\frac{1}{2}(\V)$ is the union of open cells intersecting $\V$. Therefore
$\widecheck\Sigma_\#\subset \widehat{\Sigma}_\#$ is itself a Coxeter cell complex. Additionally, $\widecheck\Sigma_\#$ is convex, since $\sigma_{x_0}(\V)\setminus N_{\frac{1}{2}}(\V)$ is convex for each $\cR$-wall $\V$.   
The main motivation for this complex comes from the following immediate consequence of  \cref{lem:lifting_disjointness+}(2):

\begin{corollary}\label[corollary]{cor:lifting_disjointness}
    If $\W, \W'$ are walls and $\widecheck\Sigma_\#\cap \W$ and $\widecheck\Sigma_\#\cap \W'$ are non-empty and disjoint, then $\W$ and $\W'$ are disjoint.
\end{corollary}

\begin{lemma}
    The complex $\widecheck\Sigma_\#$ is isomorphic to the Davis complex $\Sigma_{\widecheck L}$, where $\widecheck{L}$ is the induced labelled subcomplex of $\widehat L_\#$ with vertices $\{\{v\}:v\in L^0\}$. 
\end{lemma}

\begin{proof}
    The link at a vertex in $\widecheck\Sigma_{\#}$ is precisely $\widecheck L$, and $\widecheck\Sigma_{\#}$ inherits a framing $(\op{tp}, \widecheck L)$ from $\widehat{\Sigma}_\#$, where gluing isomorphisms are the identity on appropriate stars (see \cref{eg:gluing_iso_blowups}). Since $\widecheck\Sigma_\#$ is simply connected, we conclude by \cref{thm:framings_iso_cond} that $\widecheck\Sigma_\#$ is isomorphic to $\Sigma_{\widecheck L}$.
\end{proof}

\begin{proposition}\label[proposition]{prop:blowups_bipodal}
    $\widehat{\Sigma}_\#$ is bipodal.
\end{proposition}

\begin{proof}
    Let $x\in \widehat\Sigma_\#^0$, and let $\W, \W'$ share a common adjacent vertex in the same $\W,\W'$-halfspaces as~$x$. We may assume without loss of generality that $x=x_0$, where $x_0$ was the vertex used to define $\widecheck\Sigma_\#$ above. Let $\V$ be a wall containing $\W\cap \W'$. We wish to show that if $\W\notin\mathcal{E}_x$, then $\V\notin \mathcal{E}_x$. Thus, we may assume that $\W$ is not perpendicular to $\W'$, so that neither of them is an $\mathcal R$-wall.
    
    We first claim that if $\U$ is a $\cR$-wall separating $x$ from $\W\cap \W'$, then $\U$ separates $x$ from $\V$. Indeed, if $\U$ intersected $\V$ then it intersects $\W$ or $\W'$. In either case, \cref{lem:Helly+}(2) implies that $\mathcal{U}$ intersects $\V\cap \W=\W\cap \W'$ (\cref{rmk:residues}), which is a contradiction.

    Thus we may assume that no $\cR$-wall separates $x$ from $\W\cap \W'$, i.e. that $\W\cap \W'$ intersects $\widecheck\Sigma_\#$. Since $\W\notin\mathcal{E}_x$, there is a wall $\mathcal{U}$ such that $\U\cap \widecheck\Sigma_\#$ separates $x$  from $\W\cap \widecheck\Sigma_\#$. But  $\widecheck\Sigma_\#$ is a Davis complex, and hence bipodal by \cite{DyerHohlweg}, so there is a wall $\U'$ such that $\U'\cap \widecheck\Sigma_\#$ separates $x$ from $\V\cap \widecheck\Sigma_\#$ in $\widecheck\Sigma_\#$. It follows from \cref{cor:lifting_disjointness} that $\U'$ separates $x$ from $\V$ as desired.
\end{proof}

\begin{proposition}
    \label[proposition]{prop:BPI_prop}
    $\widehat\Sigma_\#$ satisfies the Bounded Pairwise Intersection Property: there is a bound $K$, depending only on $\widehat\Sigma_\#$ such that any set of walls of size $\geq K$ contains a pair of disjoint walls.
\end{proposition}

\begin{proof}
    Let $S$ be a set of pairwise intersecting walls. By \cref{lem:Helly+}(1), the number of $\cR$-walls in $S$ is bounded by $\dim(\widehat{\Sigma}_\#)$. Thus it suffices to bound the size of $S$ when $S$ does not contain any $\cR$-walls. 
    To this end, we aim to find a basepoint~$x_0$ such that $\widecheck{\Sigma}_\#$ intersects all walls in $S$. Since $\widecheck{\Sigma}_\#$ is the Davis complex of a Coxeter group, it satisfies the Bounded Pairwise Intersection Property \cite{NR03}. So, if such a translate can be found, we can recover the BPI property for all of $\widehat{\Sigma}_\#$ using \cref{cor:lifting_disjointness}.  
    
    Fix a vertex $x\in X$. For each $\cR$-wall $\V$, let $\sigma_{x}(\V)$ be the halfspace of $\V$ that contains~$x$ and let $\sigma_{x}^*(\V)$ be the other halfspace. 
    Given a pair of $\cR$-walls $\V_1, \V_2$, we say that $\V_1\preceq \V_2$ if $\sigma_{x_0}(\V_1)\subseteq \sigma_{x}(\V_2)$. We also say an $\cR$-wall $\V$ is \textbf{misbehaved} if $\W\subset \sigma_{x}^*(\V)$ for some $\W\in S$. 
    
    Note that by the DCC, for every $\cR$-wall $\V'$, there is a $\preceq$-minimal $\cR$-wall $\V$ with $\V\preceq\V'$. Furthermore, if $\V'$ is misbehaved, then so is $\V$. Finally, note that $\preceq$-minimal, misbehaved $\cR$-walls pairwise intersect, and so by \cref{lem:Helly+}(1), only finitely many $\preceq$-minimal $\cR$-walls are misbehaved. 
    We now consider the coorientation of $\cR$-walls $\sigma$, where
    \[
        \sigma(\V) = \begin{cases}
            \sigma_{x}^*(\V) & \text{if $\V$ is $\preceq$-minimal and misbehaved,}\\
            \sigma_{x}(\V) & \text{otherwise}
        \end{cases}
    \]
    Then $\sigma$ differs from $\sigma_x$ on finitely many  walls, and so $\sigma$ satisfies the DCC. Furthermore, for any pair $\V_1, \V_2$ of $\cR$-walls, $\sigma(\V_1)\cap\sigma(\V_2)\neq \emptyset$, since $\sigma$ differs from~$\sigma_x$ only on $\preceq$-minimal walls. Thus $\bigcap_{\V\in \mathscr{W}_\cR}\sigma(\V)$ is non-empty by \cref{lem:lifting_disjointness+}(1).
    Therefore, we may replace $x$ with a vertex $x_1$ in $\bigcap_{\V\in \mathscr{W}_\cR}\sigma(\V)$, and repeat the above process until there are no $\preceq$-minimal misbehaved $\cR$-walls. This process terminates, since otherwise we would obtain an infinite decreasing chain of halfspaces that all contain some wall $\W\in S$, which is impossible.
    Once this process terminates, we obtain $x_n\in X$ such that $\sigma_{x_n}(\V)$ intersects all walls in $S$ for any $\cR$-wall $\V$. Therefore, we conclude by \cref{lem:lifting_disjointness+}(2) that $\bigcap_{\V\in \mathscr{W}_\cR}\sigma_{x_n}(\V)$ intersects all walls in $S$, and so we may take $x_n$ as our desired basepoint for~$\widecheck{\Sigma}_\#$.
\end{proof}

Theorem~\ref{thm:blowups_biaut} follows now from Propositions~\ref{prop:blowups_bipodal} and~\ref{prop:BPI_prop} in view of Lemma~\ref{lem:bip} and Theorem~\ref{thm:bip_BPI_implies_PW}.

\section{A condition for biautomaticity}

This section is devoted to the proof of \cref{thm:biaut_criterion}. We will appeal to a path system method of \cite{Sw}. 
We follow the main steps of \cite{OP}, where the path system is inspired by the normal cube paths in $C$ of \cite{NR98}, except that we repeatedly \emph{project back} onto $X$. More precisely, we define the \textit{voracious projection $p_{x_0}(x)$} of a vertex $x\in X^0$ in the direction of base vertex $x_0\in X^0$. The paths joining $x$ to $x_0$ in our path system are combinatorial geodesics passing through the iterates $p^i_{x_0}(x)$.

\subsection{Voracious projection}

Choose a base vertex $x_0$ of $X^1$. For $x\in X^0$, let $\ell(x)$ (or $\ell_{x_0}(x)$ if the base vertex needs to be specified) be the distance in~$X^1$ from $x$ to~$x_0$. For $y,x \in X^0$ we write $y\preceq x$ (or $y\preceq_{x_0} x$) if $y$ lies on a geodesic edge-path in $X^1$ from~$x_0$ to $x$. 
For $x\in X^0$, let $\op{Shi}(x)$ (or $\op{Shi}_{x_0}(x)$) be the set of vertices in the component of $X^1\setminus\bigcup \mathcal E_{x_0}$ containing $x$ (called a \textbf{Shi component}). 

\begin{theorem}
\label{thm:well0}
The restriction of $\preceq$ to $\op{Shi}(x)$ has a smallest element.
\end{theorem}

\begin{proof} We use the argument from \cite{OP} and \cite{PY}. It suffices to show that for each $p_0,p_n\in \op{Shi}(x)$ there is $p\in \op{Shi}(x)$ satisfying $p_0\succeq p\preceq p_n$. Let $(p_0,p_1,\ldots,p_n)$ be the
vertices of any embedded edge-path $\pi$ from $p_0$ to $p_n$ in the Shi component of $x$. Such a path exists, for example the geodesic edge-path in $X^1$ from $p_0$ to $p_n$ satisfies this condition.
Let $L=\max_{i=0}^n\ell (p_i)$. 

We will now modify $\pi$ and replace it by another embedded edge-path (possibly not geodesic) from $p_0$ to $p_n$ with vertices in $\op{Shi}(x)$, so that there is no
$p_i$ with $p_{i-1}\prec p_i\succ p_{i+1}$. Then we will be able to choose $p$ to be the smallest $p_i$ with respect to $\preceq$.

If $p_{i-1}\prec p_i\succ p_{i+1}$, then apply bipodality to $x=x_0,y=p_i, w=p_{i-1},z=p_{i+1}$.
Let $\W, \W'$ be the hyperplanes of $C$ separating $p_i$ from $p_{i-1},p_{i+1}$, respectively, which do not belong to $\mathcal E_{x_0}$. Let $R$ be the cube guaranteed by the bipodality of~$X$ with $r\in X^0$ the vertex of $R$ opposite to $p_i$. 

We now replace the subpath $(p_{i-1},p_i,p_{i+1})$ of $\pi$ by the concatenation of geodesic edge-paths in $X^1$ from $p_{i-1}$ to $r$ and from $r$ to $p_{i+1}.$ These edge-paths stay in the same Shi component, since they do not intersect any hyperplane in $\mathcal E_{x_0}$.
This decreases the complexity of $\pi$ defined as the tuple $(n_L,n_{L-1},\ldots, n_1)$, where $n_j$ is the number of $p_i$ in $\pi$ with $\ell(p_i)=j$, with lexicographic order. After possibly removing a subpath, we can assume that the new edge-path is embedded. After finitely many such modifications, we obtain the desired path.
\end{proof}

We give another characterization of the smallest element of $\op{Shi}(x)$, following \cite{DS}.

\begin{definition}
For $x\in X^0$ let $\mathscr{W}(x)$ (or $\mathscr{W}_{x_0}(x)$) be the set of hyperplanes in $\mathcal E_{x}$ separating $x$ from~$x_0$. Let $P(x)\subset X^0$ (or $P_{x_0}(x)$) be the set of vertices $p$ in $X^0$ satisfying $p\preceq x$ and separated from $x$ by each hyperplane in $\mathscr{W}(x)$. 
\end{definition}

\begin{theorem} 
\label{thm:well}
The restriction of $\preceq_{x_0}$ to $P_{x_0}(x)$ has a largest element $p$. Furthermore, $p$ is the smallest element in $\op{Shi}_x(x_0)$ with respect to $\preceq_x$.
\end{theorem}

\begin{proof}
We adapt the proof from \cite[\S4.2]{DS}. We first prove $$P_{x_0}(x)=\{y\in \op{Shi}_x(x_0)\mid y\preceq_{x_0} x\}.$$ The $\supseteq$ inclusion is obvious. The $\subseteq$ inclusion follows from the observation that for $y\preceq_{x_0} x$, the walls $\W\in \mathcal E_{x}\setminus \mathscr{W}_{x_0}(x)$ do not separate $x_0$ from $y$.

Now, let $p$ be the smallest element in $\op{Shi}_x(x_0)$ with respect to $\preceq_x$, guaranteed by Theorem~\ref{thm:well0}. In particular, $p$ lies on a geodesic edge-path from $x$ to $x_0$. Consequently, $p$ is the smallest element of $\{y\in \op{Shi}_x(x_0)\mid y\preceq_{x_0} x\}$, which equals $P_{x_0}(x)$, with respect to $\preceq_x$. Thus $p$ is the largest element of $P_{x_0}(x)$ with respect to the inverted order, which coincides with $\preceq_{x_0}$ on $P_{x_0}(x)$.
\end{proof}

We can now introduce the tool carried over from \cite{OP} and \cite{DS}.

\begin{definition} We call the largest element of $P(x)$ from Theorem~\ref{thm:well} the \textbf{voracious projection} of $x$ to $x_0$ and denote it by~$p(x)$ (or $p_{x_0}(x)$). 
\end{definition}

\begin{remark}
\label{rem:base}
If $x_1\in P_{x_0}(x)$, then $P_{x_1}(x)=P_{x_0}(x)$.  
\end{remark}

\begin{lemma}
\label{lem:bound}
There is a uniform constant $D$ (depending only on $C$ and $X^1$) such that for any $x,x_0\in X^0,$ the vertices $x,p_{x_0}(x)$ are at distance $\leq D$. 
\end{lemma}

Alternatingly, for {\rm{CAT(0)}} Coxeter cell complexes, this can be deduced from \cite[Lem 3.3]{Me}, see also \cite[Lem 4.3]{OP}. Furthermore, following the lines of \cite[Prop 3.4 and Cor 3.5]{Me}, one can deduce from Lemma~\ref{lem:bound} that $C(X)$ is locally finite, though we will not need this in our article.

\begin{proof}[Proof of Lemma~\ref{lem:bound}] The proof is similar to that of \cite[Lem~4.5(2)]{DS}. By Theorem~\ref{thm:well}, $p_{x_0}(x)$ is the smallest element in $\op{Shi}_x(x_0)$ with respect to $\preceq_x$. Given $x$, the set $\mathcal E_x$ is finite, and so if we vary $x_0$, there are only finitely many possible $\op{Shi}_x(x_0)$, and consequently finitely many possible $p_{x_0}(x)$. Thus, given $x$, all possible $p_{x_0}(x)$ are at a uniform distance from $x$. Since $X^1$ is $G$-cocompact, there is such a uniform bound $D$ that does not depend on $x$.
\end{proof}

We can now define inductively the path system $\mathcal P$. For each $x_0,x\in X^1$, a geodesic edge-path~$\gamma$ from $x_0$ to $x$ is in $\mathcal P$ if it passes through $p_{x_0}(x)$ and its subpath from $x_0$ to $p_{x_0}(x)$ belongs to $\mathcal P$ or $x_0=p_{x_0}(x)$. Note that a path starting at~$gx_0$ is in $\mathcal P$ if its translate under~$g^{-1}$ belongs to $\mathcal P$.

\subsection{Fellow traveller}

We fix a base vertex $x_0$ in $X^0$. The proofs of the following Lemma~\ref{lem:part2} and Corollary~\ref{cor:part2} are also carried over from \cite{OP}, but the remaining arguments are new.

\begin{lemma}
\label{lem:part2} Suppose that for $x,y\in X^0$, we have 
$y\preceq x$. Then $p(y)\preceq p(x)$.
\end{lemma}

\begin{proof} It suffices to prove $p(y)\in P(x)$. We have $p(y)\preceq y\preceq x$. If $\W\in \mathscr{W}(x)$, and $\W$ separates $y$ from $x_0$, then we
 have $\W\in \mathscr{W}(y)$. Consequently, $\W$ separates $p(y)$ from $y$, and hence from $x$.
\end{proof}

\begin{corollary}
\label{cor:part2} Let $\gamma, \gamma'\in \mathcal P$ start at $x_0$ and end at neighbors $y,x\in X^0$. Then for each~$i$ the distance between $\gamma(i)$ and $\gamma'(i)$ is $\leq 2D$.
\end{corollary}

Here $\gamma(i)$ denotes the $i$th vertex on the path $\gamma$, where $\gamma(0)$ is the first vertex, and $\gamma(n)$ is the last vertex for $n$ greater than the length of $\gamma$.
\begin{proof}
Let $x,y\in X^0$ be neighbors with $\ell(y)<\ell(x)$.  Since $p(x)\preceq y \preceq x$, iterating Lemma~\ref{lem:part2}, we obtain $$\cdots \preceq p^2(y) \preceq p^2(x)\preceq p(y) \preceq p(x) \preceq
y\preceq x,$$ 
where $p^k$ is defined inductively as $p^0(x)=x$ and $p^k(x)=p(p^{k-1}(x))$ for $k>0$.

Let $1\leq i\leq \ell(y)$. We then have $\ell (p^{k}(y))\leq i\leq \ell(p^{k}(x))$, or $\ell (p^{k+1}(x))\leq i\leq \ell(p^{k}(y))$, for some $k\geq 0$. 
Furthermore, by Lemma~\ref{lem:bound}
we have that both $\gamma(i),\gamma'(i)$ are at distance $\leq D$ from
$p^{k+1}(x)$ (respectively, $p^{k+1}(y)$) in $X^1,$ and so the distance between $\gamma(i)$ and $\gamma'(i)$ is $\leq 2D$.
\end{proof}

\begin{lemma}
\label{lem:follow} Suppose that edges $x_0y_0,xy$ of $X^1$ are dual to a hyperplane $\W$ of $C$ that separates $x_0,x$ from $y_0,y$. Then $p_{x_0}(x)p_{y_0}(y)$ is an edge (dual to $\W$). \end{lemma}
\begin{proof} 
We induct on the maximum of the distance between $p_{x_0}(x)$ and $x_0$ and $p_{y_0}(y)$ and $y_0$. If both of them are $0$, then we are done. Otherwise, assume without loss of generality $p_{y_0}(y)\neq y_0$.
Then there exists $w\in P_{y_0}(y)$ a neighbor of~$y_0$ on a geodesic edge-path from~$y_0$ to $y$. Let $R$ be a minimal cube guaranteed by the bipodality of $X$, with $y$ replaced by $y_0$ and $z=x_0$.  Then the vertex $x_1$ opposite to $y_0$ in $R$ belongs to $X^0$. By the minimality of $R$, the last edge $y_1x_1$ of a geodesic edge-path in $X^1$ from~$w$ to~$x_1$ is dual to $\W$. By the third bullet point in \cref{def:bipodal_subgraph}, we have $y_1\in P_{y_0}(y)$. Since $\mathscr{W}_{x_0}(x)=\mathscr{W}_{y_0}(y)$, we have $x_1\in P_{x_0}(x)$. Replacing $x_0,y_0$ by $x_1,y_1,$ by Remark~\ref{rem:base} we can appeal to induction.
\end{proof}

\begin{lemma}
\label{lem:part3}
Let $\gamma_x, \gamma_y\in \mathcal P$ start at neighbors $x_0,y_0$ and end at $y\in X^0$. Then for each~$i$ the distance between $\gamma_x(i)$ and $\gamma_y(i)$ is bounded by a uniform constant.
\end{lemma}

\begin{proof}
We induct on $\ell(y)$, where we assume without loss of generality that $y_0$ is closer to $y$ than $x_0$. If $y=y_0$, then there is nothing to prove. Suppose now $y\neq y_0$. Let $\W$ be the hyperplane of $C$ dual to the edge $x_0y_0$.

Assume first $\W\notin \mathscr{W}_{x_0}(y)$. Then we have $\mathscr{W}_{x_0}(y)=\mathscr{W}_{y_0}(y)$. Consequently, by Remark~\ref{rem:base} we have $p_{x_0}(y)=p_{y_0}(y)$ and we can invoke induction by replacing $y$ by $p_{y_0}(y)$. 

Second, assume $\W\in \mathscr{W}_{x_0}(y)$. Then $x=p_{x_0}(y)$ and $x_0$ lie in the same half-space for~$\W$. Let $\alpha$ be a geodesic edge-path in $X^1$ from $y$ to $x$, whose length is uniformly bounded. Let $y'x'$ be the edge of $\alpha$ dual to $\W$. Applying Lemma~\ref{lem:follow} to $x'y'$, we obtain that the paths $\gamma'_x,\gamma'_y\in \mathcal P$ from $x_0$ to $x'$ and $y_0$ to $y'$ fellow travel. It remains to apply Corollary~\ref{cor:part2} to the paths $\gamma_x,\gamma'_x$ and $\gamma_y,\gamma'_y$.
\end{proof}

\subsection{Regularity}

By $2^{\mathcal E_x}$ we denote the family of all the subsets of $\mathcal E_x$.

\begin{definition}
\label{def:reg}
Let $M$ be the following directed graph. We start with the vertex set $V$ of pairs $(x,\U)$, where $x\in X^0$ and $\U\in 2^{\mathcal E_x}.$ Suppose that in $V$ we have $(x_0,\U_0), (x,\U)$ with $\U=\mathscr{W}_{x_0}(x)$ such that:
\begin{enumerate}[(a)]
\item none of the hyperplanes in $\U_0$ separate $x_0$ from $x$, and
\item for each hyperplane in $\U_0$ there is a disjoint hyperplane in $\U$, and
\item $p_{x_0}(x)=x_0$.
\end{enumerate}

Then for each geodesic edge-path $\gamma$ from $x_0$ to $x$ in $X^1$ we attach in $M$ a corresponding directed path $\alpha$ from $(x_0,\U_0)$ to $(x,\U)$ of length $\ell_{x_0}(x)$. Note that, as a result, in general, the vertex set of~$M$ is strictly larger than $V$. The graph~$M$ comes with an obvious nondegenerate simplicial map $m \colon M\to X^1$ sending each $(x,\U)$ to $x$, and sending each $\alpha$ above to $\gamma$. 

The set of \textbf{start} vertices $S_0$ is the set of all $(x,\emptyset)$, and the set of \textbf{accept} vertices~$S_\Omega$ is $V$. The collection $\mathcal M=\{M,m,S_0,S_\Omega\}$ is an example of an \textbf{automaton over $(X^1,G)$} described in \cite[\S1]{Sw}. Its \textbf{induced path system $P(\mathcal M)$} is the set of the images under $m$ of all the directed paths in $M$ starting in $S_0$ and ending in $S_\Omega$. 
\end{definition}

\begin{lemma}
We have $P(\mathcal M)=\mathcal P$.
\end{lemma}
\begin{proof}
Let $\gamma$ be an edge-path of length $j$ in $X^1$ starting at $x_0$.
We argue inductively on $j\geq 0$ that
$\gamma$ belongs to $\mathcal P$ if and only if $\gamma=m(\alpha)$ for some directed edge-path~$\alpha$ in $M$ starting at $(x_0,\emptyset)$ and ending at $(x,\mathscr{W}_{x_0}(x))$

This is true for $j=0$ by our choice of $S_0$. Now let $n>0$ and suppose that we have verified the inductive hypothesis for all $j<n$. Let $\gamma$ be an edge-path of length $n$ in $X^1$ starting at $x_0$ and ending at $x$.

Suppose first $\gamma\in \mathcal P$. Let $p=p_{x_0}(x)$.
By the definition of~$\mathcal P$, the subpath $\gamma'$ of~$\gamma$ from $x_0$ to $p$ belongs to $\mathcal P$. 
By the inductive hypothesis, $\gamma'=m(\alpha')$ for some directed edge-path $\alpha'$ in $M$ starting at $(x_0,\emptyset)$ and ending at $(p,\mathscr{W}_{x_0}(p))$
We will now show that $M$ has a directed edge-path from $(p,\mathscr{W}_{x_0}(p))$ to $(x,\mathscr{W}_{p}(x))$ sent under $m$ to $\gamma\setminus \gamma'$.
To do that, we verify the conditions from
Definition~\ref{def:reg} with $(x_0,\mathcal U_0)$ replaced by $(p,\mathscr{W}_{x_0}(p))$. Condition~(a) follows from $p\preceq_{x_0} x$. Since
$p\in P_{x_0}(x)$, we have that $\mathscr{W}_{x_0}(p)$ is disjoint from $\mathscr{W}_{x_0}(x)$, which implies Condition~(b) and $\mathscr{W}_{x_0}(x)=\mathscr{W}_{p}(x)$ (which is part of the inductive hypothesis for $j=n$). Condition~(c), which is $p_p(x)=p$, follows from Remark~\ref{rem:base}. 

Conversely, let $\alpha$ be a directed edge-path in $M$ starting at $(x_0,\emptyset)$. Let $\alpha'$ be the maximal proper subpath of $\alpha$ starting at $(x_0,\emptyset)$ and ending at a vertex of~$V$, which by the inductive assumption has form $(p,\mathscr{W}_{x_0}(p))$, with $m(\alpha')\in \mathcal P$.
By the definition of the edges, $\alpha\setminus \alpha'$ connects $(p,\mathscr{W}_{x_0}(p))$ to $(x,\mathscr{W}_{p}(x))$ satisfying the Conditions~(a,b,c).
By Condition~(a), we have $p\preceq_{x_0}x$. By Condition~(b), we have $\mathscr{W}_{x_0}(x)=\mathscr{W}_{p}(x)$. Thus by Condition~(c) and Remark~\ref{rem:base} we have $p=p_{x_0}(x)$. Consequently, $m(\alpha)\in \mathcal P$, as desired.
\end{proof}

Note that if we replace $S_0, S_\Omega$ by $S_0',S_\Omega'$ consisting only of those vertices that map under $m$ to a given vertex orbit $O$ in $X^0$, then the corresponding $P(\mathcal M')$ will be the intersection of $\mathcal P$ with the set of paths that start and end in $O$. Furthermore, $\mathcal M'$ is \emph{finite-to-one} in the sense that $m'$ is finite-to-one. Theorem~\ref{thm:biaut_criterion} follows now from \cite[Thm 1.1]{Sw} applied to $\mathcal M'$, via Corollary~\ref{cor:part2} and Lemma~\ref{lem:part3}.

\end{document}

%% file: gluing_iso.tex
\[\vcenter{\hbox{
\begin{tikzpicture}
    
    \def\len{1.5};

    \draw[rectangle, gray!20!white, fill] (0,0) -- (\len,0) -- (\len, \len) -- (0,\len);
        
    \draw[very thick, ito_orange] (-\len,0) -- (0,0);
    \draw[very thick, ito_teal] (0,0) -- (\len,0);
    \draw[thick] (\len,0) -- (\len,\len);
    \draw[very thick, ito_orange] (\len,\len) -- (0,\len);
    \draw[very thick, ito_teal] (0,\len) -- (-\len,\len);
    \draw[thick] (-\len,\len) -- (-\len,0);

    \node at (0.5*\len, 0.5*\len) {$Z$};
    
    \draw[very thick, ito_red] (0,0) -- (0,\len);
    \filldraw (0, 0.5*\len) circle (0pt) node[left, ito_red] {$e$};

    \draw[very thick, ito_green] (0,\len) -- (0,2*\len);
    \draw[very thick, ito_green] (0,0) -- (0,-\len);


    \node at ({0.5*\len},{1.5*\len}) {$n$};
    \draw[thick] ([shift=(135:0.75*sqrt(2)*\len)] 0.5*\len, 1.5*\len) 
            arc (135:-45:{0.5*sqrt(2)*\len});

    \node at ({-0.5*\len},{1.5*\len}) {$m$};
    \draw[thick] ([shift=(45:0.75*sqrt(2)*\len)] -0.5*\len, 1.5*\len) 
            arc (45:225:{0.5*sqrt(2)*\len});

    \node at ({0.5*\len},{-0.5*\len}) {$m$};
    \draw[thick] ([shift=(45:0.75*sqrt(2)*\len)] 0.5*\len, -0.5*\len) 
            arc (45:-135:{0.5*sqrt(2)*\len});

    \node at ({-0.5*\len},{-0.5*\len}) {$n$};
    \draw[thick] ([shift=(135:0.75*sqrt(2)*\len)] -0.5*\len, -0.5*\len) 
            arc (135:315:{0.5*sqrt(2)*\len});
\end{tikzpicture}}}
\qquad \quad
\vcenter{\hbox{\begin{tikzpicture}

    \coordinate (s1) at (-3,0);
    \coordinate (st1) at ($(s1)+(1,1)$);
    \coordinate (t1) at ($(s1)+(2,0)$);
    \coordinate (r1) at ($(s1)+(1,-1)$);

    \draw[darkgray] (s1) -- (st1) node[pos=0.5, above left]{2}
                        -- (t1) node[pos=0.5, above right]{2}
                        -- (r1) node[pos=0.5, below right]{$m$}
                        -- (s1) node[pos=0.5, below left]{$n$};
    \draw[very thick] (st1) -- (t1);
    
    \filldraw[ito_orange] (s1) circle (2pt) node[left] {$\{s\}$};
    \filldraw[ito_red] (st1) circle (2pt) node[above] {$\{s,t\}$};
    \filldraw[ito_teal] (t1) circle (2pt) node[right] {$\{t\}$};
    \filldraw[ito_green] (r1) circle (2pt) node[below] {$\{r\}$};


    \draw[very thick, ->] (0,0) -- (1,0) node[pos=0.5, above] {$j_{e, Z}$};

    \coordinate (s2) at (2,0);
    \coordinate (st2) at ($(s2)+(1,1)$);
    \coordinate (t2) at ($(s2)+(2,0)$);
    \coordinate (r2) at ($(s2)+(1,-1)$);

    \draw[darkgray] (s2) -- (st2) node[pos=0.5, above left]{2}
                        -- (t2) node[pos=0.5, above right]{2}
                        -- (r2) node[pos=0.5, below right]{$m$}
                        -- (s2) node[pos=0.5, below left]{$n$};
    \draw[very thick] (s2) -- (st2);
    
    \filldraw[ito_orange] (s2) circle (2pt) node[left] {$\{s\}$};
    \filldraw[ito_red] (st2) circle (2pt) node[above] {$\{s,t\}$};
    \filldraw[ito_teal] (t2) circle (2pt) node[right] {$\{t\}$};
    \filldraw[ito_green] (r2) circle (2pt) node[below] {$\{r\}$};
\end{tikzpicture}
}}\]